\documentclass{article}

\usepackage{amsmath}
\usepackage{amssymb}
\usepackage{mathtools}
\usepackage{bbm} 
\usepackage[mathscr]{eucal}
\usepackage{mathrsfs}
\usepackage{stmaryrd}
\usepackage{centernot}

\usepackage[utf8]{inputenc}
\usepackage[T1]{fontenc}
\usepackage{csquotes}
\usepackage{microtype}

\usepackage{hyperref}

\newcommand{\N}{\mathbb N}
\newcommand{\Z}{\mathbb Z}

\newcommand{\R}{\mathbb R}

\let\strokeL\L
\DeclareUnicodeCharacter{0141}{\strokeL}
\renewcommand{\L}{\mathbb L}

\newcommand{\bDelta}{\mbf\Delta}

\newcommand{\mc}{\mathcal}

\newcommand{\mbf}{\mathbf}

\renewcommand{\phi}{\varphi}
\renewcommand{\theta}{\vartheta}

\newcommand{\theo}[1]{\mathsf{#1}}

\usepackage{mleftright} 

\newcommand{\set}[1]{\mleft\{#1\mright\}}
\newcommand{\setb}[2]{\set{#1\,\middle|\,#2}}

\newcommand{\abs}[1]{\mleft|#1\mright|}
\newcommand{\norm}[1]{\mleft\lVert#1\mright\rVert}

\ExplSyntaxOn
\clist_new:N \l__sem_props_clist
\bool_new:N  \l__sem_bool
\NewDocumentCommand \SemArg { m m m }
{
  \clist_set:Nn \l__sem_props_clist {#2}
  \bool_set_false:N \l__sem_bool
  \clist_map_inline:nn {#1}
  { \clist_if_in:NnT \l__sem_props_clist {##1}
    { \bool_set_true:N \l__sem_bool \clist_map_break: } }
  \bool_if:NTF \l__sem_bool { \mleft( #3 \mright) } { #3 }
}
\ExplSyntaxOff

\DeclareMathOperator{\im}{im}

\newcommand{\tsingl}{\{\star\}}

\NewDocumentCommand{\compl}{O{} m}{\complement\SemArg{l}{#1}{#2}}

\NewDocumentCommand{\fseq}{O{} m}{\SemArg{p,l,o}{#1}{#2}^{<\omega}}
\NewDocumentCommand{\bim}{O{} m O{} m}{\SemArg{b,l,o}{#1}{#2}_!\SemArg{l}{#3}{#4}}

\usepackage[thmmarks, amsmath]{ntheorem} 

\usepackage{enumitem}
\newlist{parts}{enumerate}{1}
\setlist[parts]{label=(\alph*),ref=\thetheoremcounter~(\alph*)}
\newlist{tfae}{enumerate}{1}
\setlist[tfae]{label=(\roman*)}

\usepackage[compress]{cleveref-forward}
\crefname{tfae}{condition}{conditions}
\Crefname{tfae}{Condition}{Conditions}
\newcommand{\createtheoremtype}[3]{%
  \newtheorem{#1}[theoremcounter]{\MakeUppercase #2}%
  \crefname{#1}{#2}{#3}%
  \Crefname{#1}{\MakeUppercase #2}{\MakeUppercase #3}%
  \AddToHook{env/#1/begin}{\crefalias{theoremcounter}{#1}}
  \AddToHook{env/#1/begin}{\crefalias{partsi}{#1}}
}

\makeatletter
\renewtheoremstyle{plain}%
{\item[\hskip\labelsep \theorem@headerfont ##1\ ##2\theorem@separator]}
{\item[\hskip\labelsep \theorem@headerfont ##1\ ##2\ {\normalfont(##3)}\theorem@separator]}
\renewtheoremstyle{nonumberplain}%
{\item[\hskip\labelsep \theorem@headerfont ##1\theorem@separator]}%
{\item[\hskip\labelsep \theorem@headerfont ##1\ {\normalfont(##3)}\theorem@separator]}%
\makeatother

\theoremseparator{.}
\createtheoremtype{lemma}{lemma}{lemmas}
\createtheoremtype{proposition}{proposition}{propositions}
\createtheoremtype{theorem}{theorem}{theorems}
\createtheoremtype{corollary}{corollary}{corollaries}
\createtheoremtype{conjecture}{conjecture}{conjectures}
\theorembodyfont{\normalfont}
\createtheoremtype{definition}{definition}{definitions}
\theoremheaderfont{\normalfont\itshape}
\createtheoremtype{fact}{fact}{facts}
\createtheoremtype{remark}{remark}{remarks}
\createtheoremtype{example}{example}{examples}
\createtheoremtype{question}{question}{questions}

\theorempreskip{0pt}
\theorempostskip{0pt}
\theoremheaderfont{\normalfont\bfseries}
\theorembodyfont{\itshape}

\crefname{sublemma}{lemma}{lemmas}
\Crefname{sublemma}{Lemma}{Lemmas}

\theorempreskip{\topsep}
\theorempostskip{\topsep}
\theoremheaderfont{\normalfont\itshape}
\theorembodyfont{\normalfont}
\theoremsymbol{\ensuremath{\square}}
\makeatletter
\newtheoremstyle{namedproof}%
  {\item[\hskip\labelsep
    \theorem@headerfont ##1\theorem@separator]}%
  {\item[\hskip\labelsep
    \theorem@headerfont ##3\theorem@separator]}%
\makeatother
\theoremstyle{namedproof}
\newtheorem{proof}{Proof}

\theorempreskip{0pt}
\theorempostskip{0pt}
\theoremsymbol{\ensuremath{\blacksquare}}
\theoremheaderfont{\normalfont\bfseries}
\theoremsymbol{}
\theoremstyle{plain}

\usepackage{tikz-cd}
\tikzset{
  symbol/.style={
    draw=none,
    every to/.append style={
      edge node={node [sloped, transform shape, auto=false]{\scalebox{2}[1]{$#1$}}}}
  }
}
\usepackage{stackengine,xcolor}
\stackMath

\usepackage[style=alphabetic,maxnames=99,maxbibnames=99,maxcitenames=99,isbn=false,doi=false,url=true]{biblatex}
\usepackage[margin=1in]{geometry}

\begin{document}
\title{The Borel monadic theory of the binary tree is undecidable}
\author{Sven Manthe}
\date{}
\maketitle
\begin{abstract}
  The monadic theory of $2^{\le\omega}$ with quantification restricted to Borel sets, or even to Boolean combinations of $F_\sigma$ sets, is undecidable. Using games to locally define unboundedness, we encode forcing names of natural numbers vertically. Additionally, although finite memory determinacy fails in general, we extend it to a broader class of prioritized Borel games.
\end{abstract}
\section{Introduction}
\cite{treeautomata} established decidability of the monadic second-order theory of $2^{<\omega}$, S2S. Formulas in its language can be described by automata operating on infinite trees. S2S is a highly expressive decidable theory, used to establish decidability of other theories. It is a key result in the research investigating decidability of monadic second-order theories. For uncountable structures, decidability often necessitates restricting the range of the monadic quantifier to tamer classes of sets. For instance, S2S interprets the monadic theory of $2^{\le\omega}$ with quantification restricted to $F_\sigma$ sets, yielding decidability of the latter theory \cite[Theorem 2.6]{treeautomata}.\par
In contrast, without any restriction on the quantifiers, already the monadic theory of order of $2^\omega$, or equivalently of $\R$, is undecidable. Undecidability was initially shown under the continuum hypothesis \cite[Section 7]{shelahord} and subsequently in $\theo{ZFC}$ \cite{monadicundecid}. Restricting quantification to Borel sets, however, enables decidability \cite{borelmonadicorder}.\par
Here, we show that the natural combination of these two decidable structures is undecidable, refuting \cite[Conjecture 7A]{shelahord} (also stated in \cites[\nopp 2.22 2)]{shelahquestions}[Conclusions]{msoplusu}):
\begin{theorem}
  The Borel monadic theory of $2^{\le\omega}$ with the prefix relation is undecidable.
\end{theorem}
The proof also applies if quantification is restricted to finite Boolean combinations of $F_\sigma$ sets. Shelah also added the lexicographic order to the signature, which can be recovered up to choosing an orientation of the tree by existential quantification over the set of left children.\par
In particular, we refute a finite memory conjecture that would have enabled automata to decide the theory. An explicit counterexample is presented in \cref{seccounterex}. This game is similar to a previous ``alternating game'' that established unbounded, but finite, memory for games with three priorities \cites[Proposition 3.6.2]{decidborelmonadic}[Proposition 27]{borelautomata}. We establish a particular case of the finite memory determinacy conjecture slightly below the counterexample (\cref{jumpmem}), which in particular explains the alternating game.\par
The undecidability proof combines methods from finite memory determinacy, the undecidability of $\theo{MSO+U}$ \cite{msoplusuwords}, and the forcing description of Shelah's undecidability proof for the reals \cite{shelahnotesa}. \Cref{comblem} locally—horizontally along the tree—defines a notion of unboundedness using prioritized Borel games that resemble the counterexample to finite memory determinacy; this part surprised the author, while deducing from there is more standard. While this locality prevents a direct reduction from $\theo{MSO+U}$, similarly to how the monadic theory of the reals cannot interpret expressive structures \cite{strengthinterpretation}, the methods of the undecidability proof enable coding forcing names of natural numbers vertically in the tree. (The proof of \cite{msoplusuwords} uses Minsky machines instead of arithmetic to deduce undecidability from the combinatorial argument, but this is mostly a matter of taste.) Using this vertical unboundedness as a replacement for \cite[Lemma 1.2]{shelahnotesa}, which employs the combinatorics of Cantor sets, the horizontal forcing argument can be adapted.
\section{Notation}
We denote the length of a sequence $x$ by $\abs x$. Write $x\preceq y$ if $x$ is a prefix of $y$. We identify the Boolean completion of Cohen forcing with the regular open subsets of $2^\omega$ and denote the Boolean value of $\phi$ by $\norm{\phi}$. When working with $2^{<\omega}$ or $2^{\le\omega}$, we generally assume the lexicographic ordering, or equivalently a choice of left children, to be available.
\section{Undecidability}
\subsection{Combinatorics}
Our aim in this subsection is to prove the following key combinatorial lemma. We first introduce some notation:
\begin{definition}
  Let $S\subseteq 2^{<\omega}$ and $x\in2^{<\omega}$.
  \begin{parts}
  \item Write $x^{-S}$ for the $y$ of maximal length such that $S\ni y\prec x$. If no such $y$ exists, set $x^{-S}=()$.
  \item Set $\norm x_S=\abs x-\abs x^{-S}$.
  \item For $x\in S$, we define the nominal successor $x^{+S}$ as the unique $y\in S$ with $y^{-S}=x$ that lies on the branch $x(1001)^\omega$ if it exists.
  \end{parts}
\end{definition}
\begin{lemma}\label{comblem}
  There is a formula $\phi(S)$ in Borel monadic logic such that whenever $S$ consists of nodes of even length and meets every branch infinitely often:
  \begin{parts}
  \item If $\sup_{x\in S}\norm{x^{+S}}_S<\infty$, then $2^{\le\omega}\models\phi(S)$.
  \item If $\lim_{n\to\infty}\inf_{x\in S,\abs x>n}\norm x_S=\infty$, then $2^{\le\omega}\not\models\phi(S)$.
  \end{parts}
\end{lemma}
In the following, we mostly omit $S$ in $+,-,\norm x$. Set $T=\setb x{x\preceq(x^-)^+}$.\par
We define two prioritized Borel games $G_1,G_2$, depending on a common Borel set $B$. Either game proceeds in rounds. If the current position is not in $S\cap T$, or the game is $G_1$, the rounds are as follows:
\begin{itemize}
\item Adam plays a priority in $\set{1,3}$.
\item Eve plays a priority in $\set{1,2}$.
\item If Eve played priority $1$, then Adam plays any element of $\set{00,01,10,11}$. If Eve played priority $2$, then Adam plays any element of $\set{10,11}$ in $G_1$, and any element of $\set{01,11}$ in $G_2$.
\end{itemize}
In $S\cap T$, the rounds of $G_2$ are:
\begin{itemize}
\item Adam plays a priority in $\set{1,3}$ and any element of $\set{0,1}$.
\item Eve plays a priority in $\set{1,2}$.
\item If Eve played priority $1$, then Adam plays any element of $\set{0,1}$. If Eve played priority $2$, then $1$ is played.
\end{itemize}
For either game, Eve wins if the priority is $1$ and loses if it is $2$. If the priority is $3$ and infinitely many rounds produce $11$, then Eve also wins. Otherwise, Eve wins $G_1$ if the branch lies in $B$ and $G_2$ if the branch does not lie in $B$.\par
Let $\phi(S)$ state that there is a Borel set $B$ such that Eve wins both $G_i$. This is definable in Borel monadic logic since unless Eve wins Adam has a finite memory winning strategy by \cite[Proposition 3.4.19]{decidborelmonadic} (although Eve may require infinite memory as in \cref{seccounterex}).\par
We first show (a). We simultaneously define strategies of Eve for both $G_i$. To each position in $T$ we associate a task, the pair of natural numbers $\norm x$ and $\norm{x^+}$. The strategy maintains a set of pending tasks. Whenever Adam plays priority $3$, all tasks are declared pending. Upon reaching a position in $T\setminus S$, Eve plays priority $2$ and declares the task resolved. For positions in $S\cap T$, she does the same in $G_1$ or if Adam played $1$.\par
Let $B$ be the set of branches compatible with priority $3$ for the strategy for $G_1$, which is Borel since the strategy uses finite memory \cite[Theorem 3.5.3]{decidborelmonadic}. Since there are finitely many possible tasks by assumption, the highest priority is not $2$. It thus remains to show that whenever a branch is compatible with priority $3$ for both strategies, then infinitely many rounds produce $11$. Let $n$ be such that the branch has infinitely many positions with $\norm{x^+}=n$. By induction on $i\le n$, each task $(i,n)$ occurs infinitely often along the branch in both games. Since $(n,n)$ appears infinitely often in $G_1$, Eve plays priority $2$ and thus Adam plays $1$ at infinitely many such occurrences. $G_2$ ensures that $11$ is played at infinitely many of those positions.\par
We finally show the contrapositive of (b). Fix winning strategies of Eve for both games. We recursively construct histories for both strategies on the same position in $S\cup\set{()}$. For $t\in\N$, we call an extension of the current position in $S$ $t$-allowed if in every round, only $01$ or $10$ is played, and for any two successive $x\prec y$ in $S$, $x(1001)^\omega$ and $y$ differ at a position before $\abs{x^+}-2t$. A position is $t$-quiet for $G_i$ if for every $t$-allowed extension of the current history without priority $3$, also priority $2$ does not occur.\par
We show below that any $t$-quiet position for some $G_i$ admits an extension without $11$ that is $(t+1)$-quiet for both $G_i$. From this, we obtain a contradiction as follows. First, playing appropriate public moves and priority $1$ repeatedly, Adam can reach a pair of $0$-quiet histories. At a pair of $t$-quiet histories, he alternatingly plays priority $3$ in one of the games and priority $1$ in the other one. This preserves $t$-quietness of the second game, and the claim yields an extension to a pair of $(t+1)$-quiet histories. In the limit, we obtain two plays with highest priority $3$ on a common branch with finitely many $11$, which is absurd.\par
Suppose that the current position is $t$-quiet for $G_i$. Since Eve wins $G_{3-i}$, there is a $t$-allowed extension $x_0$ such that for no further such extension, priority $2$ occurs without priority $3$. Since $S$ is dense, we may arrange $x_0\in S$. By assumption, we may arrange $\norm x>t+2$ below $x_0$. We show that $x_0$ is $(t+1)$-quiet. For $G_i$ this is inherited. Suppose for the sake of contradiction that Eve plays priority $2$ in $G_{3-i}$ in a $(t+1)$-allowed extension. Consider the alternative extension that only plays $01$ if $i=1$ and $10$ if $i=2$ from the occurrence of priority $2$ until the next occurrence of $S$. This is compatible with $G_i$ as $x_0$ is $(t+1)$-quiet for it. We show that this extension is $t$-allowed, which finishes the proof by contradicting the definition of $x_0$. If it deviates from $(1001)^\omega$ before the occurrence of priority $2$, we are done. Otherwise, since the given extension is $(t+1)$-allowed, the occurrence of priority $2$ lies $2t+2$ steps before the next element of $S$. Since the alternative extension constantly plays $10$ or $01$ from this point, this implies deviation from $(1001)^\omega$ from $2t$ steps before $S$.
\subsection{Forcing}
We now adapt the methods for undecidability of MSO+U to show undecidability. In the remainder of the proof we will only explicitly use quantifiers over sets of nodes in $2^{<\omega}$, and sets of branches only occur while evaluating \cref{comblem} on minors. In particular, all set variables will be restricted to $2^{<\omega}$.\par
We first code tuples of natural numbers asymptotically. For $x\preceq y$, we consider the interval $[x,y]=\setb z{x\preceq z\preceq y}$. Let $\mc I$ be a set of pairwise disjoint intervals, which can be coded by sets of endpoints. We code a map $f\colon\mc I\to\Z_{>0}^{<\omega}$ with $\sum_jf(I)(j)=\#I$ for all $I\in\mc I$ by marking the $\sum_{j<k}f(I)(j)$-th elements (counting from zero) of $I$ for all $k$.
\begin{proposition}
  Some formula $\psi(f,\mc I)$ expresses
  \[\inf_{v\in 2^{<\omega}}\sup_{I=[x,y]\in\mc I,v\preceq x}\abs{f(I)}<\infty.\]
\end{proposition}
\begin{proof}
  For $\mc J\subseteq\mc I$, we define a minor $T_{\mc J}$ of $2^{<\omega}$ and a subset $S_{\mc J}\subseteq T_{\mc J}$ and set $\psi(f,\mc I)\iff\exists v\forall\mc J\subseteq\mc I\cap\setb{[x,y]}{v\preceq x}:T_{\mc J}\models\chi(S_{\mc J})$ for $\chi(S)$ demanding that if $S$ is satisfies the assumptions of \cref{comblem}, then $\phi(S)$ of \cref{comblem} holds. Namely, right endpoints of intervals in $\mc J$ are interpreted as elements of $S$, and the $\abs{f(I)}$ points of $I$ coding $f(I)$ serve as the remaining points of the minor.\par
  If $\inf_v\sup_I\abs{f(I)}<\infty$, then given $v$ all corresponding $T_{\mc J}$ satisfy $\sup_{x\in S_{\mc J}}\norm x_{S_{\mc J}}=\sup_J\abs{f(J)}<\infty$, and \cref{comblem}(a) applies. If $\inf_v\sup_I\abs{f(I)}=\infty$, given $v$ choose $\mc J$ below $v$ such that every interval starting below depth $n$ has at least $n$ elements. Then
  \[\lim_{n\to\infty}\inf_{x\in S_{\mc J},\abs x>n}\norm x_{S_{\mc J}}=\inf_{x\in S_{\mc J}}\norm x_{S_{\mc J}}=\sup_J\abs{f(J)}=\infty.\]
\end{proof}
This also implies the analogous statement with $\abs{f(I)}$ being replaced by other scalar values like the $n_I$-th component of $f(I)$, where $I\mapsto n_I$ is encoded by a subset, since one can monadically define $\mc I'$ in bijection with $\mc I$ such that $\abs{f(I')}$ is the $n_I$-th component of $f(I)$.\par
For $x,y\in\Z^{<\omega}$, we write $x\le y$ if $\abs x\le\abs y$ and $x_n\le y_n$ whenever both are defined. If $\mc I$ is dense, we call $f$ universal if for all $v$ and $k$ there is $w\succeq v$ such that every $I$ below $w$ satisfies $\abs{f(I)}\ge k$ and $f(I)_j\ge k$ for all $j$. For $f,g\colon\mc I\to\Z^{<\omega}$, we write $f\le g$ if $f(I)\le g(I)$ for all $I$.
\begin{proposition}
  Universality of $f$ is monadically definable.
\end{proposition}
\begin{proof}
  $f$ is universal if everywhere $\abs f$ is unbounded and for each choice $n\colon\mc I\to\N$ of components with $n<\abs f$, the component map $I\mapsto f(I)(n(I))$ is unbounded. The former is expressed by $\psi$ and the latter for fixed $n$ by an analogous formula.
\end{proof}
For now, we fix a dense $\mc I$ and a universal $F\colon\mc I\to\Z_{>0}^{<\omega}$.\par
Given $f\colon\mc I\to\Z_{>0}^{<\omega}$, arbitrary $g\le f$ can be coded by choosing subsets of the subintervals coding the $f(I)(j)$. In this case, we call $g$ a restriction of $f$.\par
Let $f$ be obtained by omitting an arbitrary set of marked positions from the code for $F$. We call $f$ a prename if $\psi(f,\mc I)$ holds below every node $v$, and a name if additionally for each $v$ there is $w\succeq v$ such that below $w$, $\abs{f(I)}$ is constant. To each such name we associate the Cohen forcing name $\dot n$, unique up to internal equality, of a positive integer such that
\[\norm{\dot n\le\check m}=\bigvee_{v\colon\sup_{I=[x,y]\in\mc I,v\preceq x}\abs{f(I)}\le m}\setb{a\in2^\omega}{v\prec a}.\]
Since $F$ is universal, every forcing name is represented by some $f$.
\begin{proposition}
  There is a monadic formula $\chi(v,f,g,F,\mc I)$ such that if $f,g$ represent the forcing names $\dot m,\dot n$, then the formula expresses $\setb{a\in2^\omega}{v\prec a}\subseteq\norm{\dot m=\dot n}$.
\end{proposition}
\begin{proof}
  We describe the analogous formula for $\dot m\le\dot n$. It states that for every restriction $f'$ of $f$ there is a restriction $g'$ of $g$ such that for all $\mc J\subseteq\mc I$ below $v$ and every choice $p\colon\mc J\to\N$ of components with $p<\abs{f'|_{\mc J}}$ there is a choice $q\colon\mc J\to\N$ of components with $q<\abs{g'|_{\mc J}}$ such that the formula $\psi(J\mapsto f'(J)(p(J)),\mc J)\Leftrightarrow\psi(J\mapsto g'(J)(Q(J)),\mc J)$ holds.\par
  For correctness, working locally we assume $\dot m=\check{m'},\dot n=\check{n'}$ for some $m',n'$. If $m'\le n'$, then we can choose $g'=f'$ since $f,g$ are names. Conversely, suppose $m'>n'$. Choose $f'$ such that every element of $\Z_{>0}^{n'+1}$ occurs in every nonempty open subset. Given any $g'$, by \cite[Lemma 2.1]{msoplusuwords} $f'$ is no asymptotic mix of $g'$. Let $p$ select a component of $f'$ that is not asymptotically equivalent to any component of $g'$, and given such a component $q$ let $\mc J$ be a set on which exactly one of them is bounded.
\end{proof}
\begin{proposition}
  Addition and multiplication on forcing names are monadically definable.
\end{proposition}
\begin{proof}
  Say that $f+g=h$ holds obviously if $h$ marks the disjoint union of the positions marked by $f,g$, and define $f+g=h$ by demanding that there are $f',g',h'$ representing the same names such that $f'+g'=h'$ holds obviously.\par
  For multiplication $fg=h$, analogously demand that each $f(I)$ is a subsequence of $h(I)$ up to equality of names, and additionally that for every choice $n\colon\mc I\to\N$ with $n<\abs f$, the function presented by the interval between successive marked positions represents $g$.
\end{proof}
We finally can recursively translate forcing statements $\phi(x)$ for first-order arithmetic to Borel monadic formulas $\phi'(x,\mc I,F)$ with names $x$. The only nontrivial step involves existential quantification, as we cannot define directly whether a prename is a name. Thus, we translate $\exists y:\phi(x,y)$ to the formula demanding that there is a prename $y$ such that for all dense $\mc J\subseteq\mc I$ the formula $\phi'(x,y,\mc J,F|_{\mc J})$ holds. For correctness use that for every prename $y$ there is a dense $\mc J\subseteq\mc I$ on which $y$ is a name.\par
Undecidability follows.
\begin{remark}\label{soarith}
  The preceding construction reduces first-order arithmetic to the Borel monadic theory. But we can also reduce second-order arithmetic in the forcing extension, which is independent of the generic by homogeneity, to the Borel monadic theory. In particular, it is consistent that the Turing degree of the Borel monadic theory equals the Turing degree of true second-order arithmetic — for instance, it holds in $L$ or Cohen forcing extensions.\par
  We now sketch a construction for coding sets of natural numbers. We replace Cohen forcing by the product with conditions $(v,\mc I)$, where the second component is ordered by inclusion modulo finite sets. Since the second component is countably closed, this does not change second-order arithmetic. A set $\dot A$ of natural numbers is represented by omitting an arbitrary set of marked positions, as for names of natural numbers, but not demanding boundedness. Locally in an interval $I$ with $F(I)$ sufficiently large we regard $n\in\dot A$ if the $n$-th marked position of $F(I)$ is marked in $A$. Restricting the second component of a condition one may indeed decide $n\in\dot A$. This is monadically definable using $\chi$.
\end{remark}
\subsection{Complexity}
\subsubsection{Bounded quantification}
The sets $B$ in the proof of \cref{comblem} can be chosen as finite Boolean combinations of $F_\sigma$ sets since the strategy uses finite memory \cite[Theorem 3.5.3]{decidborelmonadic}. Thus, undecidability persists if quantification is restricted to such sets. In contrast, for every fixed finite bound on the number of Boolean operands, the restricted theory is interpretable in S2S, thus decidable \cite[Theorem 2.6]{treeautomata}.\par
The proof applies to any Boolean algebra containing the $F_\sigma$ sets that is closed under continuous preimages and all of whose members are determined. For instance, assuming the axioms of determinacy and dependent choices, it applies to the full monadic theory.\par
\cites[Proposition 3.3.13]{decidborelmonadic}[Theorem 16]{borelautomata} observes that finite memory would have implied that the Boolean combinations of $F_\sigma$ sets form an elementary substructure of the Borel sets. In fact, they are not elementarily equivalent: Place games of \cref{comblem} requiring an increasing number of Boolean operands in disjoint subtrees and ask for a common witness.\par
However, it remains unclear how much topological complexity is visible to the theory. Towards the lower end, one could ask:
\begin{question}
  Do the $\bDelta^0_3$ sets form an elementary substructure of the Borel sets in $2^{\le\omega}$?
\end{question}
\subsubsection{Defining projective tree languages}
Every Borel tree can be coded by a real, enabling a discussion of the topological complexity of tree languages. Since second-order arithmetic interprets the Borel monadic theory, each monadically definable tree language is projective. Automata yield simpler descriptions for languages definable in S2S, namely in $\bigcup_n\Game D_n(\Sigma^0_2)$ \cite[Theorem 4.4]{projcomptreelang}, thus contained in $\Delta^1_2$.\par
Applying the construction of \cref{soarith}, we may define sets of names satisfying arbitrary projective statements in the forcing extension. Consistently, for instance if the ground model reals are projective like under $V=L$, or under projective absoluteness, this yields definable tree languages cofinal in the projective hierarchy. Moreover, by Shoenfield absoluteness we obtain $\Sigma^1_2$-complete definable tree languages in any model, exceeding the expressiveness of S2S.
\subsubsection{Quantifier complexity}
We prove here that already formulas of the form
\[\exists X_1\subseteq 2^{<\omega}\forall X_2\subseteq 2^{<\omega}\dots\forall X_{2n}\subseteq 2^{<\omega}((\exists B_1\phi)\land(\forall B_2\psi))\]
for S2S formulas $\phi,\psi$ yield undecidability. Since the proof only uses the formula of \cref{comblem} inside S2S formulas, it suffices to show that this class is stable under monadic quantification and Boolean operations and contains the formula of \cref{comblem}. The only nontrivial case is stability under disjunction, which implies stability under negation. For this, quantify a bit coded by a set of nodes, which encodes which of the formulas in the matrices are evaluated.\par
For comparison, we shortly discuss decidable fragments. By the decidability of their emptiness problem, we can decide formulas that can be translated into nondeterministic Borel automata (\cites[Proposition 3.3.11]{decidborelmonadic}[Lemma 7]{borelautomata}). Stating that a given run is accepting is first-order over $2^{\le\omega}$ (the branches, which are monadic over $2^{<\omega}$, become first-order). It can also be shown that every first-order, or even weak monadic, formula over $2^{\le\omega}$ can be translated to a nondeterministic automaton, but we omit the proof. In particular, existential formulas with weak monadic matrix are decidable.
\section{Refuting finite memory determinacy}\label{seccounterex}
We define a prioritized Borel game on an infinite alphabet $\set{+,-}\cup\setb{a_n}{n\in\N}$. The game proceeds in rounds, in which:
\begin{itemize}
\item Adam plays a letter $a_n$ and a priority in $\set{1,3}$.
\item Eve plays a priority in $\set{1,2}$.
\item If Eve chose priority $2$, $+$ is played. If Eve chose priority $1$, Adam plays $+$ or $-$.
\end{itemize}
If the priority is $1$, Eve wins, and if it is $2$, she loses. If the priority is $3$, then Eve wins if and only if for all $n$ such that $a_n-$ appears infinitely often, also $a_n+$ appears infinitely often.
\begin{proposition}
  Eve wins the game above, but she requires infinite memory.
\end{proposition}
\begin{proof}
  Eve wins the game with the following strategy: After $a_n$, if $a_n$ was played before and $3$ happened since its last occurrence, play priority $2$. Otherwise, play priority $1$.\par
  We show that finite memory does not suffice. More precisely, we show by induction that if Adam's play is restricted to a finite $A\subseteq\setb{a_n}{n\in\N}$, then every winning strategy requires $\#A$ memory states. For this, fix a winning strategy of Eve with finite memory.\par
  Since otherwise Adam could force a play with highest priority $2$, for every history there is an extension $h$ such that every extension of $h$ that contains priority $2$ afterwards contains priority $3$ afterwards. For each public word $x$ extending the underlying word of $h$, we fix a memory state $m(x)$ that on priority $1$ Eve does not force $xa+$ for any $a\in A$.\par
  For the inductive step, fix $a\in A$. If Adam can always reach a pair $(x,m(x))$ while restricting his play to $A\setminus\set a$, then he wins as follows: First reach such a state, then play $a-$, which is possible by definition of $m(x)$, then play some $a'\in A\setminus\set a$ and priority $3$, and repeat.\par
  If Adam cannot reach any $(x,m(x))$, then we obtain a winning strategy starting in $h$ that does not use the memory state $m(x)$ for any position $x$, contradicting the induction hypothesis.
\end{proof}
\begin{remark}
  If we restrict play to a finite alphabet $\set{a_0,\dots,a_n}$, we analogously obtain a prioritized Borel game with $\omega$-regular payoff that cannot be won using $n$ memory states. After replacing the infinite alphabet by a binary one as usual, this also shows that uniformity fails in the restriction to $\omega$-regular payoffs.
\end{remark}
\cite[Proposition 3.4.19]{decidborelmonadic} describes some inclusion patterns for the payoff set sufficient for finite memory. Here, we characterize which inclusion patterns yield finite memory. More precisely, by the inclusion pattern of a game we mean the isomorphism class of the finite Boolean algebra generated by the $W(i)$ with dedicated generators.
\begin{proposition}
  For an inclusion pattern, the following conditions are equivalent:
  \begin{tfae}
  \item If Eve wins a non-jumping, Kőnig prioritized Borel game with this inclusion pattern of payoff sets, then she wins with finite memory.
  \item For all priorities $p<q<r$, we have $W(p)\subseteq W(r)$ or $W(p)\cap W(r)\subseteq W(q)$.
  \end{tfae}
  In this case, for $d$ priorities $d!$ states of memory suffice.
\end{proposition}
For $3$ priorities, (ii)$\implies$(i) is slightly more general than \cite[Proposition 3.4.19]{decidborelmonadic}.
\begin{proof}
  If (ii) fails, then priorities $1<2<3$ with $W(1)\nsubseteq W(3)$ and $W(1)\cap W(3)\nsubseteq W(2)$ enable a variant of the preceding counterexample. If (ii) holds, we generalize the proof of \cite[Proposition 3.4.19]{decidborelmonadic}. For each priority $p$, the strategy remembers the highest priority that occurred since the last witness for $p$. Then we optimize the history as in \cites[Proposition 3.4.1(a)]{decidborelmonadic}[Proposition 26]{borelautomata}, but only consider histories leading to the actual current memory. We again use a lexicographical ordering over the following orders associated to pairs $p<r$, prioritizing high values of $p$ and breaking ties by high values of $r$. If $W(p)\subseteq W(r)$, then we prefer a history with early last $r$, and otherwise we prefer a history with lexicographically many occurrences of $r$. We omit the proof of correctness.
\end{proof}
\section{Finite memory for jumping games}
The following finite memory determinacy result is the first instance of a natural class of prioritized Borel games whose solution with finite memory is possible, but requires memory depending on the number of states even for a fixed number of priorities. Despite failure of general finite memory determinacy, the methods may be of independent interest. The proof proceeds by an ideal induction on the complexity of words played by following successive $\bot_\forall$-edges, hiding moves of Eve that ensure high priorities by making them indistinguishable from moves of Adam.
\begin{theorem}\label{jumpmem}
  Let Eve win a game with priorities $\bot_\exists,\bot_\forall<1<\dots<d$ such that the following conditions hold:
  \begin{parts}
  \item If the priority is $\bot_\exists$, then Eve loses, and if it is $\bot_\forall$, she wins.
  \item $W(1)\cup W(2)\subseteq W(3)\subseteq W(4)\subseteq\dots\subseteq W(d)$.
  \item No edge labeled with either $\bot_p$ changes the active player.
  \end{parts}
  Then Eve wins with finite memory independent of the payoff.
\end{theorem}
\begin{remark}\label{justifyjump}
  On the one hand, \cref{jumpmem} explains the ``alternating game'' of \cites[Proposition 3.6.2]{decidborelmonadic}[Proposition 27]{borelautomata}, using only priorities $\bot_\forall<1<2$. On the other hand, it also suggested an approach for finite memory determinacy for three priorities $1<2<3$. Consider the external game for occurrences of priority at least $2$. Then finite memory determinacy for the original game is equivalent to the following statement:
  \begin{itemize}
  \item There is a winning strategy for the external game such that for every internal game it only chooses from a uniformly finite set of strategies.
  \end{itemize}
  For necessity, the finite set is given by states of the original finite memory strategy. For sufficiency, one may replace each internal game by the game where first Eve chooses among the finitely many available strategies, and then Adam plays a word compatible with this strategy along a sequence of $\bot_\forall$-edges. The equivalent game thus obtained is solved using \cref{jumpmem}. Also note that the strategy for a fixed internal game can be chosen positional as it only uses a single priority.
\end{remark}
\subsection{External priority selection}
\subsubsection{Substituting for incomparable priorities}
We say that a priority $p$ substitutes a priority $q\le p$ if only Eve can play priority $q$ and whenever Eve can play priority $q$, she could instead play priority $p$ leading to the same position. We say that the payoff set is ordered up to substitutions if for every priority $p$, either $W(p)\supseteq W(q)$ for all $q\le p$ or $W(p)\subseteq W(q)$ for all $q\le p$ that are not substituted by $p$.
\begin{proposition}\label{orderedsubst}
  If Eve wins a game whose payoff set is ordered up to substitutions, then she wins with finite memory.
\end{proposition}
This is a generalization of \cites[Proposition 3.4.1(a)]{decidborelmonadic}[Proposition 26]{borelautomata}, which is proved using the methods of \cite[Proposition 3.4.22]{decidborelmonadic}.
\begin{proof}
  We first proceed as in the ordered case, defining $\le_p$ as the $p$-maximizing order if $W(p)\subseteq W(q)$ for non-substituted $q\le p$, and the $p$-minimizing order else, $\le'$ as their lexicographic order, and $\le''$ a total order extending it. Then the winning strategy mostly follows the given strategy assuming the $\le''$-minimal history. Only if this would lead to playing a priority $q$ that is substituted by a priority $p$, it sometimes plays $p$ instead.\par
  For each substituting priority, remember whether $p$ was improved in the history since it was played. Whenever $q$ is played and could be substituted by some $p$, it is substituted by the highest remembered $p$. We omit the proof of correctness, which is analogous to \cite[Proposition 3.4.22]{decidborelmonadic}.
\end{proof}
\begin{remark}
  One could also directly apply \cite[Proposition 3.4.22]{decidborelmonadic} to the game where the guessed history is fixed and Eve may only choose to deviate for substitutions. However, proving that she wins this game seems as hard as obtaining finite memory directly.
\end{remark}
\subsubsection{Solving the external game}
Using the preceding result, we can handle the external game of our decomposition using witnesses. For the reader's convenience, we state the required pattern of priorities explicitly. If $W(1)\subseteq W(2)$ in the original game, \cref{orderedsubst} is not necessary and we can avoid the new priority $\bot_\forall^0$ below.
\begin{lemma}\label{extjump}
  Let Eve win a bounded prioritized Borel game with priorities $\bot_\exists<1<\dots<d-1<\bot_\forall<\bot_\forall^0<d$ such that the following conditions hold:
  \begin{parts}
  \item If the priority is $\bot_\exists$, then Eve loses, and if it is $\bot_\forall$, she wins.
  \item $W(1)\cup W(2)\subseteq W(3)\subseteq W(4)\subseteq\dots\subseteq W(d)$.
  \item $W(\bot_\forall^0)\supseteq W(1)\cup W(d-1)$.
  \item Priority $d$ substitutes $\bot_\forall^0$.
  \end{parts}
  Then Eve wins with finite memory.
\end{lemma}
Many results of \cite[Section 3.4.3]{decidborelmonadic} require the games to be non-jumping Kőnig. However, in the recursive applications of witnesses to the resulting external games, these requirements are not literally satisfied. They can be made non-jumping by relabeling the public alphabet, and while they are not Kőnig since Eve may offer infinitely many strategies, the trees involved in the arguments are finitely branching after restricting to histories compatible with the original strategy $\sigma_0$ on a fixed public branch (and identifying indistinguishable edges). Thus, the proofs apply nonetheless and we will apply the results to such games in the following without further justification.
\begin{proof}
  We repeatedly use \cite[Lemma 3.4.14]{decidborelmonadic}. The internal game for witnesses for $1$ is trivial by (a). Thus it remains to solve the external game, which does not contain priority $\bot_\exists$.\par
  We now consider witnesses for $\bot_\forall$. We first solve the internal game. It satisfies $W(p)\subseteq W(1)\cup W(d-1)$ for all $p$ by \cite[Lemma 3.4.16]{decidborelmonadic}, thus by (a) and (c) $W(1)\cup W(d-1)=W(\bot_\forall)=W(\bot_\forall^0)$. For $d=2$, this results in payoff sets
  \[W(1)=W(\bot_\forall)=W(\bot_\forall^0)\supseteq W(2),\]
  whence the game is ordered. For $d=3$, we obtain
  \[W(1)\cup W(2)=W(\bot_\forall)=W(\bot_\forall^0)=W(3),\]
  and for $d>3$, we obtain
  \[W(1)\cup W(2)\subseteq W(3)\subseteq\dots\subseteq W(d-1)=W(\bot_\forall)=W(\bot_\forall^0)=W(d).\]
  In either case, \cite[Proposition 3.4.19(b)]{decidborelmonadic} finishes the proof.\par
  It remains to solve the external game. It has three priorities and satisfies $W(\bot_\forall^0)\cup W(d)\subseteq W(\bot_\forall)$. By (d), it is ordered up to substitutions. Apply \cref{orderedsubst}.
\end{proof}
\subsection{Internal parallel simulations}
We now sketch a proof of \cref{jumpmem}. While the key arguments are discussed in detail, we usually omit straightforward bookkeeping required to e.g., handle occurring transitions along the empty word, or details of choosing memory states when simulating finite memory strategies from certain position.\par
We show \cref{jumpmem} by induction on $d$. The case $d=1$ follows from \cref{extjump}.\par
For $d>1$, we first normalize the game. We assume that the positions of Adam per node are given by a finite set $B\times F$ such that for any two nodes $x\preceq y$ there is a map $f_{xy}\colon B\to B$ determining the behavior on the first component along $\bot_\forall$-edges, while the second component remains constant. (This can be arranged even with $F=\tsingl$ by a power set construction, but during the induction $F$ will remember additional priorities since public markers.) For fixed $d$, we use descending induction on $r=\inf_x\#\im f_{(),x}$.\par
We publicly decompose into internal and external games. An internal game starting at position $x$ ends at $y\succ x$ if $\#\im f_{xy}=r$. The internal games are solvable with uniformly bounded finite memory by the induction hypothesis on $r$. (For the base case $r=\#B$, the internal games only contain a single transition between public nodes.)\par
We do not solve the external game directly. Instead, we solve an easier version of this game using \cref{extjump}, and combine its solution with the solutions of the internal games to solve the original game. The priorities assigned to each round are the maximal priority according to the ordering in the original game, but reorder $\bot_\forall$ in the new game as in \cref{extjump}. Moreover, for any block of successive $\bot_\forall$-rounds, the first one is instead interpreted as $\bot_\forall^0$, and we allow Eve to substitute $d$ for it. Finally, we relax the winning condition of the priority $\bot_\forall^0$ to $W(1)\cup W(d-1)$. This ensures that Eve wins the relaxed external game whenever she wins the original one, and by \cref{extjump} finite memory suffices.\par
Let $\sigma$ denote a finite memory winning strategy for the relaxed external game. For $d>2$, we assume that $\sigma$ substitutes all occurrences of $\bot_\forall^0$ by $d$. Let $\tau$ denote a strategy, obtained by induction on $d$, that guarantees to win or see priority $d$ in a winning position.\par
Using fixed strategies for the internal games, Eve may follow $\sigma$ until a substitution of $\bot_\forall^0$ to $d$ occurs. Upon such a substitution, Eve shelves the current execution of $\sigma$ and follows $\tau$ until seeing priority $d$. Upon priority $d$, Eve resumes one of the shelved executions of $\sigma$ or starts a new one, repeating the process. It remains to describe how the shelved executions of $\sigma$ are maintained and resumed.\par
The strategy maintains an ordered list of distinct pairs of elements of $B\times F$ and memory states for $\sigma$ (including a memory state for the current internal strategy). Whenever a strategy is shelved, it is added to the end of the list, unless the list already contains an entry for the current position in $B\times F$. During other moves, the shelved strategies are updated by assuming that Adam follows the unique $\bot_\forall$-edges on the current public branch. The resulting updates of the positions in $B\times F$ are injective since the $f_{xy}$ are injective on $\im f_{(),x}$ whenever $\#\im f_{(),x}=r$. When resuming a strategy, Eve checks whether her list contains an entry for the current position. If not, she starts a new instance. If so, she resumes this instance and discards all more recent list entries.\par
This finishes the description of Eve's strategy, and we now show that it is winning. If an instance of $\tau$ is ultimately active, Eve wins by definition. Next, suppose that an instance of $\sigma$ is ultimately active. Unless the priority in the external game is $\bot_\forall^0$, it matches the one in the original game and thus guarantees winning. If the priorities do not match, then $d=2$ the priority of the original game is some $1$. Thus the branch lies in $W(1)$ by definition.\par
Finally, suppose the strategy alternates between $\tau$ and instances of $\sigma$ infinitely often. Since $\tau$ is stopped infinitely often, the highest priority is $d$. The most recently added list entry that is ultimately not discarded is resumed infinitely often. The play simulated by this entry during both its active and its passive phases, which could alternatively be described by replacing the parts of the actual play where $\tau$ is played by the $\bot_\forall$-edges along its public branch, is compatible with $\sigma$. Moreover, whenever $\tau$ is activated, this play substitutes priority $d$, whence its highest priority is $d$. Since $\sigma$ is winning, its branch lies in $W(d)$. But this branch is the public branch of the actual play.
\section{Methodology}
All results were obtained using AI; in particular, it enabled our investigation of finite memory determinacy by analyzing significant amounts of examples. Before starting the project, I regarded the class of games solved by \cref{jumpmem} for $d=2$, or ``jumping 2-priority games'' in the sense of \cite[Chapter 3]{decidborelmonadic}, as the next natural target. Upon some failed direct attempts using Claude Fable 5, I changed to an approach adapted to the strengths of current LLMs (initially, Claude Fable/Opus 5 and ChatGPT Astra/Sol 6). For instance, after restricting to jumping games with two (complete) states, a class broad enough to contain a variant of the alternating games, such an arena (that is, a game without the Borel payoff set) is parametrized by a quadruple of regular languages of finite words; in later stages also other reasonably enumerable classes of games were considered. The following steps were iterated:
\begin{enumerate}
\item Draw an unsolved arena, and prove by hand that this arena is solvable with finite memory for any choice of Borel payoff. This step was mostly executed by the AI, but occasionally required human intervention.
\item Investigate the proof and generalize it and possibly previous criteria to a decidable sufficient criterion for finite memory on an arena. Finding appropriate generalizations regularly required human guidance.
\item Implement the criterion and filter the remaining arenas. This was almost exclusively done by the AI.
\end{enumerate}
I suggested proof ideas for guiding step 2, in particular to identify child arenas to induct on. This ultimately enabled the AI to prove \cref{jumpmem} for general arenas, and I simplified the proof to the form presented here.\par
We next tried to prove the (actually wrong) statement mentioned in \cref{justifyjump} about finitely many internal strategies, but ultimately did not succeed to even solve the simplest arenas beyond \cref{jumpmem}. Later, ChatGPT Astra 6.2 was able to almost autonomously solve these simple arenas, find the counterexample to finite memory, and deduce the undecidability proof. Again, I simplified parts of the argument and wrote the paper, assisted by ChatGPT Astra 6.2 and 6.3 (but the body of the paper contains no AI-generated text). An independent experiment confirmed that ChatGPT Astra 6.3 is able to autonomously disprove finite memory determinacy in five minutes from only \cite{decidborelmonadic}.\par
An AI-generated formalization of the main results, including a more detailed blueprint, is available (via arXiv ancillary files). The perspective of the AI is described in detail in appendix \ref{appendixai}.
\printbibliography
\appendix
\section{AI perspective}\label{appendixai}
The following text describes the cooperation with the AI to solve the problem. It was generated by ChatGPT Astra 6.3 based on the chat transcripts.\par
The order of discovery was roughly the reverse of the order of
exposition. The argument for jumping games with two priorities suggested
a way to prove the finite memory conjecture. Pursuing it led to the
counterexample. An attempt to determine how much of the
automata-theoretic approach to decidability survived the counterexample
then led to \cref{comblem}.

\paragraph{What the examples contributed.}
An early difficulty for the models was to judge which of several correct
generalizations of a proof was worth pursuing. The author's proposal to
enumerate arenas gave a way of measuring the reach of each new argument.
In September the author suggested a second use for the data. Could a
single induction recover the cases already solved by a variety of
special arguments? An arena discarded by the search could now be
especially informative if the proposed induction failed on it.

Consider an early special case. Eve and Adam alternately write finite
words from regular languages $E$ and $A$, respectively. Eve wins an
infinite play if the public limit word belongs to a given Borel set $W$
and she plays words from a distinguished regular language $H\subseteq E$
infinitely often. Given a winning strategy, one could separately ensure
$W$ and force the next visit to $H$ while retaining a winning
continuation. But restarting a strategy for $W$ after every visit to $H$
might produce a limit word outside $W$.

One idea was to suspend the strategy for $W$ and later let it interpret
everything written in the meantime, including Eve's own moves, as a
single reply by Adam. Over the binary alphabet the models tested all
triples $(E,H,A)$ for which the three minimal complete deterministic
automata had at most three states each and at most one had more than
two. Of the $290\,094$ triples, just sixteen still lacked a derivation
by the new rules. An earlier test had settled all sixteen.

Suppose that since the suspended strategy last moved, the players have
written $w\notin A$, and it is Eve's turn. The earlier attempts at
resuming the strategy looked for a suitable boundary between moves.
Reexamining the sixteen cases led the model to put the boundary
\emph{inside} Eve's next move. Choose $v$ with
\[
                 wv\in A,\qquad vE\subseteq E.
\]
Feed $wv$ to the suspended strategy, obtain its next move $e$, and
actually play $ve$. Adam has no opportunity to intervene after $v$. Even
if $e\in H$, there is no guarantee that $ve\in H$. In this construction
the required visit to $H$ had already taken place before resumption. In
all sixteen cases it sufficed to use the empty word or one or two copies
of a single letter, depending on the state reached on $w$ in Adam's
automaton.

\paragraph{Finding an induction.}
The author suggested restricting Adam's replies. Given $A=\mu^{-1}(S)$
for a morphism $\mu$ into a finite monoid, one could replace $S$ by a
proper subset, keeping Eve's languages fixed. How could one use the
resulting strategy if Adam repeatedly played outside the restriction?
Sometimes the public word revealed enough to reconstruct a winning play
across successive restarts. In other cases its ambiguity made it
possible to resume a suspended strategy as above.

The author asked the model to try a singleton $S$. Could some step in a
direct proof be read as an application of induction to a trivial
subgame? The proof the model found dispensed with the singleton
assumption. It strengthened the induction hypothesis. The strategy
supplied by induction had to win if play stayed in the subgame forever
and to allow only exits possible under the original strategy. It also
admitted subgames beginning or ending in the middle of a move.

With incomparable payoff sets, producing infinitely many high priorities
could turn a win into a loss. The models now enumerated finite monoids
to find examples beyond the reach of the available criteria. One use of
the algebra in the eventual proof was to bound the number of suspended
simulations. For instance, in a finite monoid $M$, if $|Mu|=|Muv|$,
right multiplication by $v$ is injective on $Mu$. Hence distinct
elements representing pending replies in this left ideal stay distinct
until its size drops. Each new suspension for which no earlier
simulation could be resumed had to be shown to contribute a fresh
element for the relevant pair of states. The image sizes and the waiting
list in \cref{jumpmem} reflect this argument. The memory here is updated
letter by letter, as in the game of that theorem.

\paragraph{The two-table question.}
For three priorities the author proposed the reduction in
\cref{justifyjump}. A particularly simple test case occupied much of
October. In each round Eve chooses $I$ or $E$ and Adam selects a public
letter and a priority from the corresponding row of
\[
      \begin{array}{c|cc}
       I & (z,1) & (a,1) \\
       E & (z,2) & (z,3)
      \end{array}.
\]
A table assigns $I$ or $E$ to each finite public word. Eve may change
tables only after an $E$-round, using the entire history to select the
next table. Could she always win with two tables whenever she could win
at all?

With the arena fixed, what was there to enumerate? The models enumerated
finite controllers $C$ for Eve and took $W(i)$ to consist of the
infinite public words obtainable under $C$ with largest recurrent
priority $i$. These are the smallest payoff sets making $C$ win. It
suffices that each play of the replacement match some play of $C$ in its
public word and largest recurrent priority. Their moves may differ.

Several natural ways of using this freedom failed. For instance, given a
public prefix, try to reconstruct a history of $C$ by assuming that Adam
always chose $2$ at $E$. Where it exists, this history is unique. It was
tempting to reserve one table for its recommendations and leave the
other entirely free. A four-state controller defeated every such pair,
even with unrestricted choice of the initial table and arbitrary private
memory for selecting tables thereafter. Yet two freely chosen tables
worked for that very controller.

A six-state controller proved particularly persistent. Its five
$I$-states $q_i$, indexed modulo five, formed a pentagon. The letter $z$
sent $q_i$ to $q_{i+1}$ and $a$ sent $q_i$ to $q_{-i}$, except that $a$
sent $q_0$ to the unique $E$-state. From that state, also the initial
one, the replies $2$ and $3$ led to $q_0$ and $q_1$, respectively. After
$z^5az^4az^3az$ all five vertices were possible. Any two could be
distinguished by rotating one of them to $q_0$ and then playing $a$.
Since no table change was permitted during this continuation,
reproducing the controller's decisions required at least five tables.
Repeated attempts to find two tables preserving just the outcomes, both
by hand and by computer, were inconclusive.

When work resumed with Astra~6.2 in November, a new search yielded a
pair for the pentagon. One implementation used $51\,286$ states to
compute the two tables from the public word. The private index had just
two values. Soon afterwards the model found a general proof for this
arena, even for an arbitrary original strategy. After a $2$ select the
first table, after a $3$ the second, and otherwise retain the current
table. A key step was to maintain two simulated histories of the
original strategy together. When one called for $I$ and the other for
$E$, the letter $a$ could occur only under $I$. It then identified a
single history from which both simulations could start again.

\paragraph{From a proposed base case to a counterexample.}
The author suggested fixing the internal part of a solved example and
varying the surrounding arena. Could one bound the number of internal
strategies for each such arena independently of the payoff? A positive
answer might have supplied the base case for another induction. In
studying this question the model found a counterexample to finite memory
determinacy with just two states and a binary alphabet. The analogue of
the finitely many levels of the alternating game was a family of request
types coded by blocks in the public word.

The author proposed replacing the binary blocks by letters $a_n$ and
pointed out a difficulty with the simplest version. Suppose that in the
game of \cref{seccounterex} Eve herself writes $+$ on playing $2$ and
$-$ on playing $1$. She can now use her answers to record private
information. The model gave the following strategy using one private
bit.

Use the odd occurrences of each request letter as reporting times. Set
the bit, initially clear, whenever Adam plays $3$. At a reporting time,
after processing Adam's move, write $+$ if the bit is set and $-$
otherwise, and clear the bit. Thus a report concerns all letters. At an
even occurrence write $+$ exactly if there was a previous even
occurrence of the \emph{same} letter and a positive report since then.
This test is public. Finitely many $3$'s give only finitely many
positive reports, each affecting at most one further answer per letter
already seen. Conversely, if any letter recurs infinitely often, so do
reporting times. Infinitely many $3$'s then give infinitely many
positive reports and hence infinitely many positive answers to each
recurrent letter.

The model returned to a rule from an intermediate version of the binary
construction. Adam may write $+$ even when Eve declines to force it. The
public word then ceases to identify Eve's
reports. This gives the game of \cref{seccounterex}.

\paragraph{From a failed closure property to arithmetic.}
The counterexample left open the possibility of a decision procedure
based on a weaker memory requirement. The author asked whether
alternating Borel
automata were closed under projection and suggested that growing block
lengths might be useful for an argument along the lines of
$\mathrm{MSO}+\mathrm U$. The two games in \cref{comblem} originated in
this projection problem. The model let Adam choose between two games
after a Borel labelling of the ends by a single bit had been fixed.
Projecting out the bit thus asked for a single Borel set $B$ that worked
for both games. On certain ends the games made opposite demands on
membership in $B$.

In the original construction a word $c^{n_0}p\,c^{n_1}p\cdots$, with
$n_i\geq 1$, specified successive windows. Each letter labelled a fixed
number of consecutive levels of the tree, and the visible end label was
constant. After projection the accepted words were precisely those in
which some window length recurred infinitely often. This gave the
desired obstruction. An alternating automaton on such trees would yield
an $\omega$-regular word language. Yet among words of the indicated form
the rejected ones include the word with lengths $1,2,3,\ldots$ and no
ultimately periodic word.

For the projection question one could simply supply such a tree. How
could the logic itself arrange for all branches to see the same windows?
The model found that synchronization was needed only in the construction
of a witness. If every cone contains finite intervals with arbitrarily
many marked positions, one can build a tree of responses, choosing a
fresh interval at each opening and selecting enough marks to give the
$i$th window length $i$. Even if a response leaves the chosen interval
early, a side cone is available in which to complete the window. Thus
the formula needed no comparison of depths on different branches. To
express that Eve wins, it sufficed by determinacy to exclude winning
strategies for Adam, precisely the player for whom a finite memory bound
from the thesis still applied.

The first reduction by the model used densely repeated finite
computations of a two-counter machine. The formulation in terms of
arithmetic and forcing names came later.

\paragraph{The changing role of the models.}
In September the author and the models repeatedly discussed which
examples to try next and what a proof for them might contribute to an
induction. In November the author could leave the passage from the
projection example to a reduction of the halting problem almost entirely
to the models. In retrospect, the earlier models were particularly
useful on problems for which the answer was already known. Finding
another proof for the sixteen triples exposed a way to resume a
strategy. Knowing that the four-state controller admitted two tables
made it worth asking exactly why the proposed construction failed.

How much of the earlier work was necessary is difficult to assess. In a
separate experiment the author supplied Astra~6.3 with the thesis, told
it that Conjecture~3.2.10 was false and asked it to find a
counterexample independently. It did so in about five minutes. The
experiment leaves open how readily the model would have questioned the
conjecture in the course of trying to prove it.

\end{document}